\documentclass[11pt]{amsart}
\usepackage{amssymb,mathrsfs,enumitem,booktabs}
\usepackage[margin=3cm]{geometry}
\usepackage[hidelinks]{hyperref}
\newtheorem{theorem}{Theorem}[section]
\newtheorem{lemma}[theorem]{Lemma}
\newtheorem{proposition}[theorem]{Proposition}
\newtheorem{corollary}[theorem]{Corollary}
\theoremstyle{definition}
\newtheorem{definition}[theorem]{Definition}
\newtheorem{example}[theorem]{Example}
\theoremstyle{remark}
\newtheorem{remark}[theorem]{Remark}
\newtheorem{question}[theorem]{Question}
\newcommand{\C}{\mathbb C}
\newcommand{\R}{\mathbb R}
\newcommand{\PP}{\mathbb P}
\newcommand{\D}{\Delta}
\newcommand{\Ds}{\Delta^k_*}
\newcommand{\mto}{\dashrightarrow}
\newcommand{\oE}{\omega_E}
\newcommand{\db}{\bar\partial}
\newcommand{\dc}{d^c}
\newcommand{\ddc}{dd^c}
\newcommand{\reg}{{\rm reg}}
\newcommand{\Te}{\widetilde T}
\DeclareMathOperator{\Vol}{Vol}
\DeclareMathOperator{\supp}{supp}

\begin{document}
\title[Correspondences across a point]{Extension of meromorphic correspondences across a point: volume criteria and slice areas}
\author{Fethi Neji}
\address{University of Gabes, Higher Institute of Informatics of Medenine, LR17ES11 Mathematics and Applications Laboratory, 6072 Gabes, Tunisia}
\email{fethi.neji@isim.rnu.tn}
\date{December 22, 2026}
\begin{abstract}
We study the extension across $0$ of meromorphic maps and correspondences $F:\Delta^k_*\dashrightarrow X$ into a compact complex manifold in terms of the mixed integrals $V_m=\int\omega_E^{k-m}\wedge(F^*\omega)^m$. Using the extension theorem of Dabbek, Elkhadhra and El Mir we show that $V_m$, $m<k$, is finite as soon as $X$ carries a transverse $(m,m)$-form $\Omega$ with $dd^c\Omega\le0$; no pluriclosed metric is needed. We obtain a volume criterion for correspondences into compact complex surfaces, possibly singular. For pluriclosed targets and $k=2$ we relate, for holomorphic maps, the period $c(f)=\int_{S^3}f^*(d^c\omega)$ to the logarithmic growth of the slice areas. Several extension statements for maps are due to Ivashkovich; we indicate which.
\end{abstract}
\maketitle

\section{Introduction}
Let $\Delta^k_*=\Delta^k\setminus\{0\}$, $k\ge2$, and let $X$ be a compact complex manifold. Extension of meromorphic maps across $0$ holds for K\"ahler targets \cite{b16} and may fail otherwise, the basic example being the projection of $\C^2\setminus\{0\}$ onto a Hopf surface. For pluriclosed targets the problem was studied by Ivashkovich \cite{b11}. In this note we look at it through the mixed integrals
\[V_m(U)=\int_{U\setminus\{0\}}\oE^{k-m}\wedge(F^*\omega)^m,\qquad U\Subset\D^k,\]
for meromorphic correspondences $F$ (Definition~\ref{d2.1}).

\subsection*{What is already known}
By \cite[Main Theorem]{b11}, for a pluriclosed target and $k\ge3$ every meromorphic \emph{map} $\Ds\mto X$ extends across $0$ (Proposition~\ref{prop:known}); for surfaces this is \cite[Corollary 1(c)]{b11}. For correspondences, \cite[Corollary 3.1]{b11} states an extension result outside a set of pure codimension two. Accordingly we claim no new extension statement for maps in this range.

\subsection*{Results}
The starting point is the following consequence of the theorems of Bishop \cite{b3,b4} and Lelong \cite{b13}.
\begin{theorem}[Volume criterion]\label{t1.1}
Let $X$ be a compact complex manifold with a Hermitian metric $\omega$ and $F:\Ds\mto X$ a meromorphic correspondence of degree $d$. Then $F$ extends to a meromorphic correspondence of degree $d$ on $\D^k$ if and only if $V_m(U)<\infty$ for $1\le m\le k$ and some neighbourhood $U$ of $0$.
\end{theorem}
We use the following special case of \cite[Theorem~5.5]{b5} (see also \cite{b15}); $B^k(\rho)$ denotes the Euclidean ball.
\begin{theorem}[Dabbek--Elkhadhra--El Mir]\label{t1.2}
Let $k\ge2$ and let $T$ be a positive $\ddc$-closed current of bidegree $(1,1)$ on $B^k(R)\setminus\{0\}$. Then $\sigma_T(B^k(\rho)\setminus\{0\})<\infty$ for every $\rho<R$.
\end{theorem}
The same theorem applies in every bidegree $(m,m)$, $m<k$. In \S\ref{ss:intermediate} we deduce that $V_m<\infty$ whenever $X$ carries a transverse $(m,m)$-form $\Omega$ with $\ddc\Omega\le0$ (Theorem~\ref{thm:Vm}). This does not require a pluriclosed metric; for instance, when $k=\dim X=3$ one always has $V_2<\infty$, so that only $V_1$ and $V_3$ matter.

\begin{theorem}[Pluriclosed targets]\label{t1.3}
Let $X$ carry a Hermitian metric $\omega$ with $\ddc\omega=0$, $k\ge2$, and let $F:\Ds\mto X$ be a meromorphic correspondence. Then:
\begin{enumerate}[label=\textup{(\alph*)}]
\item $V_1(U)<\infty$ for every $U\Subset\D^k$;
\item $F$ extends across $0$ if and only if $V_m(U)<\infty$ for $2\le m\le\min(k,\dim X)$ near $0$.
\end{enumerate}
\end{theorem}
For holomorphic and meromorphic maps the local summability of $f^*\omega$ behind the first assertion is already in \cite{b11}, and for $k\ge3$ the second holds trivially for maps. The case of interest is $k=2$:
\begin{corollary}\label{c1.4}
Let $X$ be a compact complex surface and $F:\D^2_*\mto X$ a meromorphic correspondence. Then $F$ extends across $0$ if and only if $\int_{U\setminus\{0\}}(F^*\omega)^2<\infty$ for some neighbourhood $U$ of $0$.
\end{corollary}
\begin{theorem}[Singular surfaces]\label{t1.6}
Let $X$ be a reduced compact complex space of pure dimension $2$ with a Hermitian metric in the sense of Definition~\ref{d5.1}, $k\ge2$, and $F:\Ds\mto X$ a meromorphic correspondence. Then $F$ extends if and only if $V_2(U)<\infty$ for some neighbourhood $U$ of $0$.
\end{theorem}
Finally let $k=2$, $f:B^2(\varepsilon)\setminus\{0\}\to X$ holomorphic, $\ddc\omega=0$, $\Te$ the trivial extension of $f^*\omega$, $c(f)=\int_{S_\rho}f^*(\dc\omega)$, and $a_1,a_2$ the slice areas of \S6.
\begin{theorem}[Period and slice areas]\label{t1.5}
One has $\ddc\Te=c(f)\delta_0$ and $c(f)=-\pi c_0\le0$, where $a_j(z)=c_0\log\frac1{|z|}+O(1)$, $j=1,2$. The following are equivalent: (i) $f$ extends meromorphically across $0$; (ii) $\ddc\Te=0$; (iii) $c(f)=0$; (iv) $a_1,a_2$ are bounded near $0$; (v) $\int_{B^2(\rho)\setminus\{0\}}(f^*\omega)^2<\infty$ for some $\rho>0$.
\end{theorem}
The main point of this note concerning maps is quantitative. Ivashkovich related $\ddc\Te$, the period of $\dc\omega$ and extension: see \cite[Lemma 2.5]{b11}, the computation in the proof of \cite[Lemma 3.4]{b11}, and, for the Hopf surface, \cite[Introduction, Example 1]{b11}. We show that the period is determined by the growth of the slice areas, $c(f)=-\pi c_0$, so that $f$ extends exactly when these areas remain bounded, or equivalently when $V_2$ is finite near $0$. The slice method itself goes back to \cite[\S2.2]{b11} and \cite{b10}; see also \cite{b14}.

\subsection*{Organization}
Section 2 proves Theorem~\ref{t1.1}; Section 3 gives the slice estimates; Section 4 treats pluriclosed targets and higher bidegrees; Section 5 singular surfaces; Section 6 the period criterion. Sections 7 and 8 contain examples and questions. For the extension of closed positive currents see \cite{b17,b7}; the survey \cite{b12} contains the question on image volume which motivated this work.

\section{Preliminaries and the volume criterion}
Throughout, $\D\subset\C$ is the unit disc, $\oE=\frac i2\sum_j dz_j\wedge d\bar z_j$ is the Euclidean K\"ahler form on $\C^k$ (so that $\oE^k=k!\,dV$ with $dV$ Lebesgue measure), and a Hermitian metric is identified with its fundamental $(1,1)$-form. We put $\dc=\frac i2(\db-\partial)$, so that $\ddc=i\partial\db$.
\begin{definition}[Meromorphic correspondence]\label{d2.1}
Let $D$ be a connected complex manifold of dimension $k$ and $X$ a complex manifold. A meromorphic correspondence $F:D\mto X$ of degree $d\ge1$ is a pure $k$-dimensional reduced analytic subset $\Gamma=\Gamma_F\subset D\times X$ such that the projection $\pi:\Gamma\to D$ is proper, and there is a nowhere dense analytic set $S\subset D$ with $\pi^{-1}(S)$ nowhere dense in $\Gamma$ such that $\pi$ is an unramified $d$-sheeted covering over $D\setminus S$. We write $p:\Gamma\to X$ for the second projection.
\end{definition}
For $d=1$ this is the usual notion of a meromorphic map $f:D\mto X$: $\Gamma$ is the closure of $\pi^{-1}(D\setminus S)\cong D\setminus S$, which is connected by Lemma~\ref{l2.2} below, hence irreducible, and $\pi$ is a proper modification. The indeterminacy set $I_f$ is the set of points of $D$ with a positive-dimensional fibre; it is analytic (Cartan--Remmert and Remmert), and $f$ is holomorphic on $D\setminus I_f$. A positive-dimensional fibre can occur for maps as well as for correspondences. Our correspondences are finite-valued; other conventions appear in the literature, and the results below are proved for the definition above.
\begin{lemma}\label{l2.2}
Let $M$ be a connected complex manifold and $S\subsetneq M$ a proper analytic subset. Then $M\setminus S$ is dense and connected.
\end{lemma}
\begin{proof}
The interior of $S$ is open, and closed in $M$: if $q$ lies in its closure then $q\in S$, and near $q$ the set $S$ is the common zero set of finitely many holomorphic functions on a connected neighbourhood, all vanishing on a nonempty open subset, hence everywhere there; so $q$ is interior. As $S\ne M$ and $M$ is connected, the interior of $S$ is empty, i.e. $M\setminus S$ is dense. If $M\setminus S=U_1\sqcup U_2$ with $U_i$ open and nonempty, the function equal to $1$ on $U_1$ and $0$ on $U_2$ is bounded and holomorphic on $M\setminus S$, so by Riemann's extension theorem it extends holomorphically to $M$; being continuous with values in $\{0,1\}$ on a dense set, it takes values in $\{0,1\}$ everywhere, hence is constant on the connected $M$, a contradiction.
\end{proof}

\subsection{Volume and mixed integrals}
Let $\omega$ be a Hermitian metric on $X$ and give $\D^k\times X$ the product metric. For a pure $k$-dimensional analytic subset $A$, Wirtinger's equality is a pointwise algebraic identity for complex $k$-planes in a Hermitian space: $\mathcal H_{2k}(A)=\int_{A_\reg}\Omega^k/k!$ with $\Omega=\pi^*\oE+p^*\omega$, because $A_{\rm sing}$ has dimension $<k$; see \cite{b4,b6}. By Lelong's theorem \cite{b13}, $A$ has finite volume on compact sets. For a meromorphic correspondence $F:\Ds\mto X$ of degree $d$ with graph $\Gamma$, and $U\Subset\D^k$ open, put
\begin{equation}\label{eq:Vm}
V_m(U):=\int_{\Gamma_\reg\cap\pi^{-1}(U\setminus\{0\})}(\pi^*\oE)^{k-m}\wedge(p^*\omega)^m\in[0,\infty],\qquad 0\le m\le k.
\end{equation}
For a map $f$ this equals $\int_{U\setminus(\{0\}\cup I_f)}\oE^{k-m}\wedge(f^*\omega)^m$, since $\pi^{-1}(I_f)$ is a proper analytic subset of the irreducible set $\Gamma$, hence $\mathcal H_{2k}$-null. We write $V_k(U)=\int_{U\setminus\{0\}}(F^*\omega)^k$; when $\dim X=k$ it is the volume of the image counted with multiplicity.
\begin{lemma}[Expansion of the graph volume]\label{l2.3}
For $U\Subset\D^k$ open,
\[\Vol\bigl(\Gamma\cap(U\times X)\bigr)=\sum_{m=0}^k\frac{V_m(U)}{m!\,(k-m)!},\qquad V_0(U)=d\int_U\oE^k<\infty.\]
Hence the volume is finite if and only if $V_1,\dots,V_k$ are finite. Moreover, if $X$ is a manifold of dimension $n$, then $V_m\equiv0$ for $m>n$.
\end{lemma}
\begin{proof}
Since $\Gamma\subset\Ds\times X$, the set $\Gamma\cap(U\times X)$ lies over $U\setminus\{0\}$. Now $\Omega=\pi^*\oE+p^*\omega$ is a sum of two commuting semipositive $(1,1)$-forms, so $\Omega^k=\sum_m\binom km(\pi^*\oE)^{k-m}\wedge(p^*\omega)^m$, each term being a non-negative measure on $\Gamma_\reg$; divide by $k!$. If $\dim X=n$, then $p^*\omega$ is a semipositive $(1,1)$-form of rank $\le n$ on $\Gamma_\reg$, so $(p^*\omega)^m=0$ for $m>n$. Finally $\pi$ is a $d$-sheeted covering over the complement of the nowhere dense analytic set $S$, and $\pi^{-1}(S)$ is $\mathcal H_{2k}$-null; so $V_0(U)=d\int_{U\setminus S}\oE^k=d\int_U\oE^k$.
\end{proof}
\begin{lemma}[Independence of the metrics]\label{l2.4}
Let $Y$ be a complex manifold of dimension $n$, $X$ a compact complex manifold, $\omega_Y,\omega'_Y$ Hermitian metrics on $Y$ and $\omega,\omega'$ Hermitian metrics on $X$. For a pure $n$-dimensional analytic set $A\subset Y\times X$ and a compact $K\subset Y$ there is $C>0$ such that the $2n$-dimensional volumes of $A\cap(K\times X)$ for the product metrics $\omega_Y+\omega$ and $\omega'_Y+\omega'$ satisfy $C^{-1}\Vol\le\Vol'\le C\Vol$.
\end{lemma}
\begin{proof}
$K\times X$ is compact, so $C^{-1}(\omega_Y+\omega)\le\omega'_Y+\omega'\le C(\omega_Y+\omega)$ there. For positive $(1,1)$-forms, $\alpha\le C\beta$ implies $\alpha^n\le C^n\beta^n$ (powers of positive $(1,1)$-forms are monotone). Apply Wirtinger's equality on $A_\reg$.
\end{proof}
\begin{remark}[No uniform control by $V_k$]\label{r2.5}
On a flat torus $\C^2/\Lambda$ take $f_N(z)=[(Nz_1,z_2/N)]$. Then $f_N^*\omega=\frac i2(N^2dz_1\wedge d\bar z_1+N^{-2}dz_2\wedge d\bar z_2)$, so $(f_N^*\omega)^2=2\,dV$ for all $N$, while $\oE\wedge f_N^*\omega=(N^2+N^{-2})\,dV$. Hence no inequality $V_1\le CV_k$ holds with $C$ independent of the map. Moreover $V_k\equiv0$ whenever the generic rank of $f$ is $<k$. This only shows that the implication $V_k<\infty\Rightarrow V_1<\infty$ cannot be uniform; for a single map, $k=2$ and a pluriclosed target it is the content of Theorem~\ref{t1.3}.
\end{remark}

\subsection{Bishop's theorem and the volume criterion}
\begin{theorem}[Bishop \cite{b3}; see \cite{b4}]\label{t2.6}
Let $D\subset\C^p$ be open, $E\subsetneq D$ a closed analytic subset of dimension $<p$, $W\subset\C^m$ open and $A$ a pure $p$-dimensional analytic subset of $(D\setminus E)\times W$ with locally finite $2p$-dimensional volume in $D\times W$, i.e. $\mathcal H_{2p}(A\cap L)<\infty$ for every compact $L\subset D\times W$. Then the closure of $A$ in $D\times W$ is a pure $p$-dimensional analytic subset of $D\times W$.
\end{theorem}
\begin{proposition}[Extension criterion]\label{p2.7}
Let $Y$ be a connected complex manifold of dimension $k$, $Z\subsetneq Y$ a closed analytic subset, $X$ a complex manifold with a Hermitian metric, and $F:Y\setminus Z\mto X$ a meromorphic correspondence of degree $d$ with graph $\Gamma$. Let $\overline\Gamma$ be the closure of $\Gamma$ in $Y\times X$. Then $F$ extends to a meromorphic correspondence $\widehat F:Y\mto X$ of degree $d$ if and only if
\begin{enumerate}[label=(\roman*)]
\item $\mathcal H_{2k}(\Gamma\cap L)<\infty$ for every compact $L\subset Y\times X$, and
\item $\pi:\overline\Gamma\to Y$ is proper.
\end{enumerate}
If $X$ is compact, (ii) holds automatically and (i) is equivalent to $\Vol(\Gamma\cap(K\times X))<\infty$ for every compact $K\subset Y$.
\end{proposition}
\begin{proof}
\emph{Necessity.} Let $\widehat\Gamma\subset Y\times X$ be the graph of an extension $\widehat F$, with exceptional set $\widehat S$; thus $\widehat\Gamma\cap((Y\setminus Z)\times X)=\Gamma$. Over $Y\setminus\widehat S$ the map $\pi$ is a local biholomorphism, so $\pi^{-1}(Z\setminus\widehat S)$ has dimension $<k$, and $\pi^{-1}(\widehat S)$ is a nowhere dense analytic subset of the pure $k$-dimensional $\widehat\Gamma$, hence of dimension $<k$. So $\widehat\Gamma\cap\pi^{-1}(Z)$ is nowhere dense in $\widehat\Gamma$, which gives $\widehat\Gamma=\overline\Gamma$. Now $\widehat\Gamma$ is a pure $k$-dimensional analytic subset, proper over $Y$ by definition of a correspondence, which gives (ii), and by Lelong's theorem it has finite volume on compact subsets of $Y\times X$, which gives (i).

\emph{Sufficiency.} Put $D=Y\setminus Z$, which is connected and dense by Lemma~\ref{l2.2}, with $\dim Z<k$, and let $S_F\subset D$ be the exceptional set of Definition~\ref{d2.1}.

\emph{Step 1: closure.} Let $(a,x)\in Z\times X$ and let $V\ni a$, $W\ni x$ be coordinate balls, relatively compact in larger charts. The set $\Gamma\cap((V\setminus Z)\times W)$ is a pure $k$-dimensional analytic subset of $(V\setminus Z)\times W$, and by (i) it has finite $\mathcal H_{2k}$-measure on compact subsets of $V\times W$ (the Euclidean and Hermitian metrics are comparable on compact sets). By Theorem~\ref{t2.6} (with $p=k$, $E=Z\cap V$) the closure $\overline\Gamma\cap(V\times W)$ is a pure $k$-dimensional analytic subset. Hence $\overline\Gamma$ is a pure $k$-dimensional analytic subset of $Y\times X$. Let $C$ be an irreducible component of $\overline\Gamma$: the set $C\setminus\bigcup_{C'\ne C}C'$ is nonempty and open in $\overline\Gamma$ (local finiteness of the components), hence meets the dense subset $\Gamma$, so $C\not\subset Z\times X$. Moreover $\overline\Gamma\cap(D\times X)=\Gamma$, since $\Gamma$ is closed in $D\times X$; thus $\Gamma$ is open and dense in $\overline\Gamma$.

\emph{Step 2: the bad set is small.} Let $B=\{q\in\overline\Gamma:\dim_q\pi^{-1}(\pi(q))\ge1\}$, let $R$ be the support of the relative differentials $\Omega^1_{\overline\Gamma/Y}$, and ${\rm Sing}\,\overline\Gamma$ the singular locus; these are analytic subsets of $\overline\Gamma$ (Cartan--Remmert for $B$). Put $E=(\overline\Gamma\cap\pi^{-1}(Z))\cup(\overline\Gamma\cap\pi^{-1}(\overline{S_F}))$. If $q\in\overline\Gamma\setminus E$ then $q\in\Gamma$ and $\pi(q)\in D\setminus S_F$, where $\Gamma\to D\setminus S_F$ is an unramified covering; as $\Gamma$ is open in $\overline\Gamma$, $\overline\Gamma$ is smooth at $q$ and $\pi$ is a local biholomorphism there, so $q\notin B\cup R\cup{\rm Sing}\,\overline\Gamma$. Thus $B\cup R\cup{\rm Sing}\,\overline\Gamma\subset E$. The set $E$ is nowhere dense in $\overline\Gamma$: its first part is an analytic subset containing no irreducible component (Step 1), and the second part is nowhere dense in $\Gamma$ by Definition~\ref{d2.1}, while $\Gamma$ is open and dense in $\overline\Gamma$ and disjoint from the first part. An analytic subset of $\overline\Gamma$ of dimension $k$ would contain a nonempty open subset of the pure $k$-dimensional $\overline\Gamma$, which is impossible inside $E$. Hence $B$, $R$ and ${\rm Sing}\,\overline\Gamma$ have dimension $<k$.

\emph{Step 3: the covering and its degree.} By (ii) and Remmert's proper mapping theorem, $S'=\pi(B\cup R\cup{\rm Sing}\,\overline\Gamma)$ is an analytic subset of $Y$ of dimension $<k$. Over $Y\setminus S'$, which is connected and dense by Lemma~\ref{l2.2}, the map $\pi$ is proper, has finite fibres, is unramified and has smooth source; a proper local homeomorphism with finite fibres is a covering, so $\pi$ is a finite covering there with a constant number $d'$ of sheets. At a point outside $Z\cup\overline{S_F}\cup S'$ (such points exist, the union being nowhere dense) the fibre of $\overline\Gamma$ equals that of $\Gamma$, which has $d$ points; so $d'=d$.

\emph{Step 4: $\pi^{-1}(S')$ is nowhere dense.} It is analytic in $\overline\Gamma$. If it contained a nonempty open subset $O$ of a component, we could shrink $O$ to avoid $B$ and the other components; then $\pi|_O$ has finite fibres, so $\dim\pi(O)=k$, while $\pi(O)\subset S'$ has dimension $<k$, a contradiction.

By Definition~\ref{d2.1} (with $D$ replaced by $Y$), $\overline\Gamma$ is the graph of a meromorphic correspondence $\widehat F$ of degree $d$, and $\widehat F=F$ on $D$ because $\overline\Gamma\cap(D\times X)=\Gamma$. If $X$ is compact, $\pi:\overline\Gamma\to Y$ is the restriction of the proper projection $Y\times X\to Y$ to a closed subset, hence proper; and every compact $L\subset Y\times X$ lies in some $K\times X$ with $K\subset Y$ compact, which gives the last assertion.
\end{proof}
\begin{proof}[Proof of Theorem~\ref{t1.1}]
Take $Y=\D^k$ and $Z=\{0\}$. Suppose $\Vol(\Gamma\cap(U\times X))<\infty$ for a neighbourhood $U$ of $0$. For every compact $K\subset\D^k$, $K\setminus U$ is a compact subset of $\Ds$, so $\pi^{-1}(K\setminus U)$ is compact (properness of $\pi:\Gamma\to\Ds$) and has finite volume by Lelong's theorem; hence $\Vol(\Gamma\cap(K\times X))<\infty$, and Proposition~\ref{p2.7} applies. The converse is the necessity part of Proposition~\ref{p2.7} together with Lelong's theorem. The reformulation in terms of the $V_m$ is Lemma~\ref{l2.3}.
\end{proof}
\begin{corollary}[Bounded cluster set]\label{c2.8}
Let $X$ be any complex manifold with a Hermitian metric and $F:\Ds\mto X$ a meromorphic correspondence of degree $d$ whose graph has finite volume over a neighbourhood $U$ of $0$ and lies over $U\setminus\{0\}$ in $(U\setminus\{0\})\times K$ for some compact $K\subset X$. Then $F$ extends to a meromorphic correspondence of degree $d$ on $\D^k$.
\end{corollary}
\begin{proof}
Condition (i) of Proposition~\ref{p2.7} follows as in the proof of Theorem~\ref{t1.1}. For (ii), the closure satisfies $\overline\Gamma\cap(U\times X)\subset U\times K$ ($K$ is closed). Let $L\subset\D^k$ be compact and $U'\Subset U$ a neighbourhood of $0$. Then $\pi^{-1}(L)\subset\pi^{-1}(L\setminus U')\cup\bigl((L\cap\overline{U'})\times K\bigr)$ with $\pi^{-1}(L\setminus U')$ compact, so $\pi^{-1}(L)$ is a closed subset of a compact set.
\end{proof}
\begin{remark}[The case $k=1$]\label{r2.9}
For $k=1$, the finiteness of the volume of the graph means $\int f^*\omega<\infty$: finite area implies extension. The hypothesis cannot be dropped: $f:\D_*\to E=\C/\Lambda$, $f(z)=[1/z]$ has an essential singularity (its cluster set is $E$) and infinite area, since $\int|z|^{-4}dA=\infty$.
\end{remark}

\section{Slice estimates}
Theorem~\ref{t1.2} follows from \cite[Theorem~5.5]{b5}. We record here the slice argument, which is used in Section 6.
\subsection{Positive currents of bidegree (1,1)}
Let $\Omega\subset\C^k$ be open. A positive current of bidegree $(1,1)$ on $\Omega$ has order zero and can be written
\[T=\frac i2\sum_{\alpha,\beta=1}^k t_{\alpha\bar\beta}\,dz_\alpha\wedge d\bar z_\beta,\]
where the $t_{\alpha\bar\beta}$ are complex Radon measures on $\Omega$ (normalised so that $t_{\alpha\bar\beta}$ is the coefficient times Lebesgue measure when $T$ is a smooth form), $t_{\beta\bar\alpha}=\overline{t_{\alpha\bar\beta}}$, and $(t_{\alpha\bar\beta})$ is a positive semidefinite hermitian matrix of measures \cite[Chap.~III, \S1]{b6}. In particular $t_{\alpha\bar\alpha}\ge0$ and
\begin{equation}\label{eq:cs}
|t_{\alpha\bar\beta}|\le(t_{\alpha\bar\alpha}t_{\beta\bar\beta})^{1/2}\le\tfrac12(t_{\alpha\bar\alpha}+t_{\beta\bar\beta});
\end{equation}
indeed $|t_{\alpha\bar\beta}(B)|^2\le t_{\alpha\bar\alpha}(B)t_{\beta\bar\beta}(B)$ for every Borel set $B$, and the Cauchy--Schwarz inequality over partitions of $B$ gives the bound for total variations. The trace measure is $\sigma_T=\sum_\alpha t_{\alpha\bar\alpha}$; it satisfies $T\wedge\oE^{k-1}=(k-1)!\,\sigma_T$ as measures. The current $T$ is $\ddc$-closed if $\langle T,\ddc\theta\rangle=0$ for every smooth $(k-2,k-2)$-form $\theta$ with compact support in $\Omega$.
\subsection{Pairwise identities}
\begin{lemma}\label{l3.1}
Let $T$ be as in Theorem~\ref{t1.2} and $1\le i\ne j\le k$. For every complex valued $u\in C^\infty_c(B^k(R)\setminus\{0\})$,
\begin{equation}\label{eq:pair}
\int\partial_i\db_iu\,dt_{j\bar j}+\int\partial_j\db_ju\,dt_{i\bar i}-\int\partial_j\db_iu\,dt_{i\bar j}-\int\partial_i\db_ju\,dt_{j\bar i}=0.
\end{equation}
More generally, for every $u\in C^\infty_c(B^k(R))$, the same algebraic computation gives \[\langle T,\ddc(u\Lambda)\rangle=2\times\text{(left-hand side of \eqref{eq:pair})}\] whenever $T$ is a positive current of order zero.
\end{lemma}
\begin{proof}
Let $\Lambda=\bigwedge_{l\ne i,j}\frac i2dz_l\wedge d\bar z_l$, a closed form with constant coefficients, and $\theta=u\Lambda$, so that $\ddc\theta=\ddc u\wedge\Lambda$. In
\[T\wedge\ddc u\wedge\Lambda=\tfrac i2\cdot i\sum t_{\alpha\bar\beta}\,\partial_\delta\db_\gamma u\,dz_\alpha\wedge d\bar z_\beta\wedge dz_\delta\wedge d\bar z_\gamma\wedge\Lambda\]
only the indices with $\{\alpha,\delta\}=\{\beta,\gamma\}=\{i,j\}$ contribute (any other index already occurs in $\Lambda$). With $\Theta=dz_i\wedge d\bar z_i\wedge dz_j\wedge d\bar z_j$, reordering to $\Theta$ gives the signs $+,+,-,-$ for $(\alpha,\beta,\delta,\gamma)=(i,i,j,j),(j,j,i,i),(i,j,j,i),(j,i,i,j)$. Since $dV=(\frac i2)^2\Theta\wedge\Lambda$, we have $\Theta\wedge\Lambda=-4\,dV$, and $\frac i2\cdot i\cdot(-4)=2$. Hence $\langle T,\ddc\theta\rangle=2\times$ (left-hand side of \eqref{eq:pair}), which vanishes when $u$ has compact support in $B^k(R)\setminus\{0\}$ since $T$ is $\ddc$-closed.
\end{proof}
\subsection{The key estimate}
\begin{proposition}\label{p3.2}
Let $T$ be as in Theorem~\ref{t1.2}, $1\le i\ne j\le k$ and $r,s>0$ with $r^2+s^2<R^2$. Write $z=(z_i,w)$ with $w\in\C^{k-1}$ the remaining coordinates. Then
\[t_{j\bar j}\bigl(\{0<|z_i|<r,\ |w|<s\}\bigr)<\infty.\]
\end{proposition}
\begin{proof}
Relabel so that $i=1$, $j=2$, and write $\zeta=z_1$, $w=(z_2,\dots,z_k)$, $\partial=\partial/\partial\zeta$ and ${\rm pr}_1(z)=\zeta$. Choose $r_1>r$, $s_1>s$ with $r_1^2+s_1^2<R^2$, and $\chi\in C^\infty_c(B^{k-1}(s_1))$ with $0\le\chi\le1$, $\chi\equiv1$ on $B^{k-1}(s)$. Let $A=\{s\le|w|\le s_1\}\supset\supp d\chi$. Note that $\{|\zeta|\le r_1,|w|\le s_1\}$ is a compact subset of $B^k(R)$.

\emph{Step 1: the slice measure.} For Borel $E\subset D(r_1)\setminus\{0\}$ let $a(E)=\int_{E\times B^{k-1}(s_1)}\chi(w)\,dt_{2\bar2}$. If $K\subset D(r_1)\setminus\{0\}$ is compact, then $K\times\overline{B^{k-1}(s_1)}$ is a compact subset of $B^k(R)\setminus\{0\}$ (all its points have $\zeta\ne0$), so $a$ is a positive Radon measure on $D(r_1)\setminus\{0\}$, and since $\chi\equiv1$ on $B^{k-1}(s)$,
\[t_{2\bar2}\bigl(\{0<|\zeta|<r,|w|<s\}\bigr)\le a\bigl(D(r)\setminus\{0\}\bigr).\]
It remains to show that the right-hand side is finite.

\emph{Step 2: a Poisson equation.} Define finite complex measures on $D(r_1)$, extended by zero to $\C$:
\[g_0=({\rm pr}_1)_*(\partial_2\db_2\chi\,t_{1\bar1}),\quad g_1=({\rm pr}_1)_*(\partial_2\chi\,t_{1\bar2}),\quad g_2=({\rm pr}_1)_*(\db_2\chi\,t_{2\bar1}).\]
Their integrands are supported in $D(r_1)\times A$, a compact subset of $B^k(R)\setminus\{0\}$ (here $|w|\ge s>0$, also over $\zeta=0$); by \eqref{eq:cs} and the local finiteness of $\sigma_T$ they have finite total variation. For $v\in C^\infty_c(D(r_1)\setminus\{0\})$ the function $u=v(\zeta)\chi(w)$ is admissible in \eqref{eq:pair} with $(i,j)=(1,2)$, and since only $z_1$- and $z_2$-derivatives enter,
\begin{equation}\label{eq:weak}
\int\partial\db v\,da+\int v\,dg_0-\int\db v\,dg_1-\int\partial v\,dg_2=0.
\end{equation}
With $\triangle=4\partial\db$, $\langle\db g_1,v\rangle=-\langle g_1,\db v\rangle$ and $\langle\partial g_2,v\rangle=-\langle g_2,\partial v\rangle$, this says that, in $\mathcal D'(D(r_1)\setminus\{0\})$,
\begin{equation}\label{eq:poisson}
\triangle a=h:=-4(g_0+\db g_1+\partial g_2).
\end{equation}

\emph{Step 3: a potential.} Let $N(\zeta)=\frac1{2\pi}\log|\zeta|$, so that $\triangle N=\delta_0$, $\partial N=\frac1{4\pi\zeta}$, $\db N=\frac1{4\pi\bar\zeta}$, and put
\[\psi=-4\bigl(N*g_0+(\db N)*g_1+(\partial N)*g_2\bigr).\]
The kernels are locally integrable and the $g_l$ are finite measures with compact support, so $\psi\in L^1_{\rm loc}(\C)$, and $\triangle\psi=h$ on $\C$. By \eqref{eq:poisson}, $H=a-\psi$ satisfies $\triangle H=0$ in $\mathcal D'(D(r_1)\setminus\{0\})$; by Weyl's lemma $H$ is a smooth harmonic function there (see e.g. \cite{b1}), and $a=H+\psi$ has the density $H+\psi\ge0$ a.e.

\emph{Step 4: radial integration.} The circle means $M_H(\rho)=\int_0^{2\pi}H(\rho e^{i\theta})d\theta$ satisfy $M_H''+\rho^{-1}M_H'=0$, so $M_H(\rho)=c\log\rho+b$. By Tonelli's theorem (the density is $\ge0$),
\[a(D(r)\setminus\{0\})=\int_0^r\rho\,(M_H(\rho)+M_\psi(\rho))\,d\rho,\qquad M_\psi(\rho)=\int_0^{2\pi}\psi(\rho e^{i\theta})d\theta,\]
which is finite because $\int_0^r\rho|c\log\rho+b|d\rho<\infty$ and $\int_0^r\rho|M_\psi|d\rho\le\|\psi\|_{L^1(D(r))}<\infty$.
\end{proof}

\section{Pluriclosed targets, surfaces and higher bidegree}
\subsection{Graphs of correspondences}
Let $X$ be a compact complex manifold with a Hermitian metric $\omega$, $k\ge2$, and $F:\Ds\mto X$ a meromorphic correspondence of degree $d$ with graph $\Gamma\subset\Ds\times X$ and projections $\pi,p$. Let $[\Gamma]$ be the current of integration over $\Gamma$ in $\Ds\times X$; by Lelong's theorem it has locally finite mass and is $d$-closed. Define a $(1,1)$-current on $\Ds$ by
\[\langle T,\beta\rangle:=\langle[\Gamma],p^*\omega\wedge\pi^*\beta\rangle=\int_{\Gamma_\reg}p^*\omega\wedge\pi^*\beta\]
for smooth $(k-1,k-1)$-forms $\beta$ with compact support in $\Ds$; i.e. $T=\pi_*([\Gamma]\wedge p^*\omega)$. It is well defined because $p^*\omega\wedge\pi^*\beta$ has compact support in $\Ds\times X$ ($X$ is compact).
\begin{lemma}\label{l4.1}
\textup{(a)} $T$ is a positive current of order zero, and $V_1(U)=(k-1)!\,\sigma_T(U\setminus\{0\})$ for every open $U\Subset\D^k$. \textup{(b)} If $\ddc\omega=0$, then $T$ is $\ddc$-closed.
\end{lemma}
\begin{proof}
(a) For a compact $K\subset\Ds$ the set $\Gamma\cap(K\times X)$ is compact, hence of finite $\mathcal H_{2k}$-measure by Lelong's theorem, and $|p^*\omega\wedge\pi^*\beta|\le C\|\beta\|_\infty$ on $\Gamma_\reg$ when $\supp\beta\subset K$; so $T$ has order zero. For positivity, let $\beta=\chi\bigwedge_{l=1}^{k-1}i\alpha_l\wedge\bar\alpha_l$ with $\alpha_l$ of type $(1,0)$ and $\chi\ge0$: the form $p^*\omega\wedge\pi^*\beta$ is a product of $k$ semipositive $(1,1)$-forms on the $k$-dimensional manifold $\Gamma_\reg$, hence $\ge0$. Finally $T\wedge\oE^{k-1}=\pi_*(p^*\omega\wedge\pi^*\oE^{k-1}|_{\Gamma_\reg})$, whose mass on $U\setminus\{0\}$ is $V_1(U)$ by \eqref{eq:Vm}, and $T\wedge\oE^{k-1}=(k-1)!\,\sigma_T$.

(b) Let $\theta$ be a smooth $(k-2,k-2)$-form with compact support in $\Ds$, $\alpha=\pi^*\theta$ (a form of even degree on $\Ds\times X$) and $\eta=p^*\omega$. Using $\dc d=-\ddc$ one checks
\[\ddc\alpha\wedge\eta=d(\dc\alpha\wedge\eta)+\dc(\alpha\wedge d\eta)+\alpha\wedge\ddc\eta,\]
and $\ddc\eta=p^*(\ddc\omega)=0$. The current $[\Gamma]$ is $d$-closed of bidimension $(k,k)$, hence also $\partial$-, $\db$- and $\dc$-closed, and the three forms on the right have compact support in $\Ds\times X$ ($X$ is compact). Thus $\langle T,\ddc\theta\rangle=\langle[\Gamma],\ddc\alpha\wedge\eta\rangle=0$.
\end{proof}
\begin{proof}[Proof of Theorem~\ref{t1.3}]
(a) Let $U\Subset\D^k$ be open and $\rho_1<1$. The ball $B^k(\rho_1)$ lies in $\D^k$, and by Lemma~\ref{l4.1} and Theorem~\ref{t1.2} (with $R=1$), $V_1(B^k(\rho_1))=(k-1)!\,\sigma_T(B^k(\rho_1)\setminus\{0\})<\infty$. The closure of $U\setminus B^k(\rho_1)$ is a compact subset of $\Ds$, so $\Gamma$ has finite volume over it by Lelong's theorem and the corresponding part of $V_1$ is finite. Hence $V_1(U)<\infty$.

(b) By Lemma~\ref{l2.3}, $V_0(U)<\infty$ and (a), the graph has finite volume over a neighbourhood $U$ of $0$ if and only if $V_m(U)<\infty$ for $2\le m\le k$. Apply Theorem~\ref{t1.1}.
\end{proof}
\begin{proof}[Proof of Corollary~\ref{c1.4}]
By \cite{b8}, $X$ carries a Gauduchon metric $\omega_G$, i.e. $\partial\db\omega_G=0$, hence $\ddc\omega_G=0$. Since $\dim X=2$, $V_m\equiv0$ for $m\ge3$ (Lemma~\ref{l2.3}), so Theorem~\ref{t1.3}(b) with $\omega_G$ says that $F$ extends if and only if $V_2$ is finite for $\omega_G$. For a Hermitian metric $\omega$ of the compact $X$ we have $C^{-1}\omega_G\le\omega\le C\omega_G$. Put $\alpha=p^*\omega$, $\beta=p^*\omega_G$ on $\Gamma_\reg$, so $0\le\alpha\le C\beta$. The forms $\alpha$, $C\beta-\alpha$, $\beta$ and $\pi^*\oE$ are semipositive $(1,1)$-forms on the $k$-dimensional manifold $\Gamma_\reg$, and a wedge product of $k$ of them is $\ge0$; hence $\pi^*\oE^{k-2}\wedge\alpha\wedge(C\beta-\alpha)\ge0$ and $\pi^*\oE^{k-2}\wedge\beta\wedge(C\beta-\alpha)\ge0$, i.e.
\[\pi^*\oE^{k-2}\wedge\alpha^2\le C\,\pi^*\oE^{k-2}\wedge\alpha\wedge\beta\le C^2\,\pi^*\oE^{k-2}\wedge\beta^2.\]
The same holds with $\alpha,\beta$ exchanged, so $V_2$ is finite for $\omega$ if and only if it is finite for $\omega_G$.
\end{proof}
\begin{remark}[Scope]\label{r4.2}
Only $\ddc\omega=0$ is used. The same comparison shows that, for $\dim X=2$, whenever $X$ carries one pluriclosed metric the criterion of Theorem~\ref{t1.3}(b) holds with any Hermitian metric of $X$. A Gauduchon metric ($\ddc\omega^{n-1}=0$) on a manifold of dimension $n\ge3$ does not satisfy $\ddc\omega=0$ in general, so Theorem~\ref{t1.3} does not apply to it; it nevertheless controls $V_{n-1}$ when $n\le k$, as shown below.
\end{remark}

\subsection{The intermediate integrals in higher dimension}\label{ss:intermediate}

Throughout this subsection $X$ is a compact complex manifold of dimension $n$,
$\omega$ is a Hermitian metric on $X$, $k\ge 2$, and
$F:\Delta^k_*\dashrightarrow X$ is a meromorphic correspondence of degree $d$
with graph $\Gamma$. The integrals $V_m$ are computed with $\omega$.

A real $(m,m)$-form on a complex manifold is \emph{weakly positive} if its
restriction to every $m$-dimensional complex subspace of every tangent space
is a non-negative volume form, and \emph{transverse} if all these restrictions
are positive.

\begin{definition}\label{def:Hm}
Let $1\le m\le n$. We say that $X$ satisfies $(H_m)$ if it carries a smooth
transverse $(m,m)$-form $\Omega$ such that $-dd^c\Omega$ is weakly positive.
\end{definition}

\begin{lemma}\label{lem:Hm}
\begin{itemize}
\item[(a)] Every $X$ satisfies $(H_n)$ and, if $n\ge2$, $(H_{n-1})$.
\item[(b)] If $X$ carries a Hermitian metric $h$ with $dd^c(h^m)=0$, then $X$
satisfies $(H_m)$. In particular pluriclosed manifolds satisfy $(H_1)$.
\end{itemize}
\end{lemma}

\begin{proof}
(b) Take $\Omega=h^m$. (a) For $m=n$ take $\Omega=h^n$, where $h$ is any
Hermitian metric: $dd^c\Omega$ vanishes for reasons of bidegree. For $m=n-1$
take $\Omega=h^{n-1}$, where $h$ is a Gauduchon metric \cite{b8}, so that
$dd^c(h^{n-1})=0$.
\end{proof}

\begin{theorem}\label{thm:Vm}
Let $1\le m\le\min(k-1,n)$ and suppose that $X$ satisfies $(H_m)$. Then
$V_m(U)<\infty$ for every open set $U\Subset\Delta^k$.
\end{theorem}

\begin{proof}
Let $\Omega$ be as in Definition~\ref{def:Hm}. Define a current $T_m$ of
bidegree $(m,m)$ on $\Delta^k_*$ by
\[
\langle T_m,\beta\rangle=\int_{\Gamma_{\rm reg}}p^*\Omega\wedge\pi^*\beta ,
\]
where $\beta$ is a smooth compactly supported $(k-m,k-m)$-form, that is,
$T_m=\pi_*([\Gamma]\wedge p^*\Omega)$. As in Lemma~\ref{l4.1}(a), $T_m$ is well
defined and has order zero.

\emph{Positivity.} The pull-back of a weakly positive form by a holomorphic
map is weakly positive, and the wedge product of a weakly positive form with a
strongly positive form of complementary bidegree is non-negative. Hence
$\langle T_m,\beta\rangle\ge0$ for every strongly positive test form $\beta$,
i.e. $T_m$ is a positive current.

\emph{Sign of $dd^cT_m$.} Let $\theta$ be a smooth compactly supported
$(k-m-1,k-m-1)$-form on $\Delta^k_*$, and put $\alpha=\pi^*\theta$,
$\eta=p^*\Omega$. Since
\[
dd^c\alpha\wedge\eta=d(d^c\alpha\wedge\eta)+d^c(\alpha\wedge d\eta)
+\alpha\wedge dd^c\eta
\]
and $[\Gamma]$ is $d$- and $d^c$-closed, we get
\[
\langle dd^cT_m,\theta\rangle
=\int_{\Gamma_{\rm reg}}\pi^*\theta\wedge p^*(dd^c\Omega).
\]
This is $\le0$ if $\theta$ is strongly positive, because $-dd^c\Omega$ is
weakly positive. Hence $dd^cT_m\le0$.

\emph{Finiteness of the mass.} Therefore $-T_m$ is a negative
plurisubharmonic current of bidimension $(q,q)$, $q=k-m\ge1$, on
$B^k(1)\setminus\{0\}$. The set $\{0\}$ is complete pluripolar and
$\mathcal H_{2q}(\{0\})=0$. By \cite[Theorem~5.5]{b5} (Dabbek, Elkhadhra and El Mir), $-T_m$ extends to a negative plurisubharmonic current on
$B^k(1)$. Consequently
\[
\int_{B^k(\rho)\setminus\{0\}}T_m\wedge\omega_E^{k-m}<\infty
\qquad(0<\rho<1).
\]

\emph{Comparison.} Since $\Omega$ is transverse and $X$ is compact, there is
$c>0$ such that $\Omega-c\,\omega^m$ is weakly positive. Hence, on
$\Gamma_{\rm reg}$,
\[
c\,\pi^*\omega_E^{k-m}\wedge p^*\omega^m
\le \pi^*\omega_E^{k-m}\wedge p^*\Omega ,
\]
and so
$c\,V_m(B^k(\rho))\le\int_{B^k(\rho)\setminus\{0\}}T_m\wedge\omega_E^{k-m}
<\infty$.
Finally, $\overline U\setminus B^k(\rho)$ is a compact subset of
$\Delta^k_*$, over which $\Gamma$ has finite volume by Lelong's theorem.
Hence $V_m(U)<\infty$.
\end{proof}

\begin{theorem}\label{thm:criterion}
Let $E$ be the set of integers $m$ with $1\le m\le\min(k-1,n)$ for which $X$
does not satisfy $(H_m)$, and let $U\Subset\Delta^k$ be a neighbourhood of
$0$.
\begin{itemize}
\item[(a)] If $n\ge k$, then $F$ extends if and only if $V_k(U')<\infty$ and
$V_m(U')<\infty$ for all $m\in E$, for some neighbourhood $U'\Subset U$ of $0$.
\item[(b)] If $n<k$, then $F$ extends if and only if $V_m(U')<\infty$ for all
$m\in E$, for some neighbourhood $U'\Subset U$ of $0$. In particular, if $X$
satisfies $(H_m)$ for all $1\le m\le n-2$, then $F$ always extends.
\end{itemize}
\end{theorem}

\begin{proof}
Necessity follows from Theorem~\ref{t1.1}. For sufficiency, $V_m<\infty$ for
$m\notin E$, $1\le m\le\min(k-1,n)$, by Theorem~\ref{thm:Vm}; $V_m\equiv0$
for $m>n$ by Lemma~\ref{l2.3}; and the remaining integrals are finite by assumption.
Theorem~\ref{t1.1} applies. The last assertion of (b) follows from
Lemma~\ref{lem:Hm}(a).
\end{proof}

\begin{corollary}\label{cor:cases}
\begin{itemize}
\item[(a)] If $n\le2$ and $k\ge3$, every meromorphic correspondence
$\Delta^k_*\dashrightarrow X$ extends across $0$.
\item[(b)] If $n=k=3$ ($X$ arbitrary), then $F$ extends if and only if $V_1$
and $V_3$ are finite near $0$.
\end{itemize}
\end{corollary}

\begin{proof}
Apply Theorem~\ref{thm:criterion} and Lemma~\ref{lem:Hm}.
\end{proof}

For maps, part (a) is \cite[Corollary 1(c)]{b11}, and more is true:

\begin{proposition}[after Ivashkovich]\label{prop:known}
Let $X$ be pluriclosed and $k\ge3$. Then every meromorphic map
$f:\Delta^k_*\dashrightarrow X$ extends across $0$.
\end{proposition}

\begin{proof}
Let $I_f\subset\Ds$ be the indeterminacy set; $\dim I_f\le k-2$. A dimension count on the incidence set $\{(x,L):x\in I_f\cap L\}$, $L$ running through the $2$-planes through $0$, shows that for a generic $L$ the set $I_f\cap L$ is discrete in $L\setminus\{0\}$. Choose unitary coordinates $z=(z',z'')\in\C^{k-2}\times\C^2$ with $L=\{z'=0\}$ and shrink the domain to a polydisc centred at $0$. It contains a Hartogs figure, with $k-1$ parameters and one variable taken along $L$, which avoids $0$. By \cite[Main Theorem]{b11}, $f$ extends to the complement of a minimal closed set $A$; here $A\subset\{0\}$, and if $A\ne\emptyset$, the image of every transversal $3$-sphere is not homologous to zero in $X$.

Since $I_f\cap L$ is countable, there is a small $\epsilon>0$ such that $S=\{0\}\times\{|z''|=\epsilon\}$ does not meet $I_f$. For $z'$ close to $0$, the sphere $S_{z'}=\{z'\}\times\{|z''|=\epsilon\}$ does not meet $I_f$ either, and $f(S_{z'})$ is homologous to $f(S)$. Let $\Gamma$ be the graph of $f$ and $\pi:\Gamma\to\Ds$ the projection. Since $\dim\pi^{-1}(I_f)\le k-1$, for almost every $z'\ne0$ near $0$ the ball $B_{z'}=\{z'\}\times\{|z''|\le\epsilon\}$ meets $I_f$ in a finite set and the fibres of $\pi$ over these points have dimension at most $1$. For such a $z'$, the set $\pi^{-1}(B_{z'})$ is a compact analytic chain of real dimension $4$, and its direct image in $X$ has boundary $f(S_{z'})$ (with the boundary orientation). Hence $f(S)$ is homologous to zero, so $A=\emptyset$.
\end{proof}

The next statement is a short proof, for correspondences, of an extension
property (see Remark~\ref{rem:compare}).

\begin{corollary}\label{cor:singular}
Let $Y$ be a reduced compact complex space of pure dimension $2$ and $k\ge3$.
Then every meromorphic correspondence $F:\Delta^k_*\dashrightarrow Y$ extends
to a meromorphic correspondence on $\Delta^k$.
\end{corollary}

\begin{proof}
We use the notation of the proof of Theorem~\ref{t1.6}, with $Y$ in place of $X$:
$\mu:\widetilde Y\to Y$ is a resolution of singularities, $\Gamma'$ is the
graph of the lifted correspondence, $\eta$ is the smooth semipositive form
extending $\mu^*\omega$, and $\widetilde\omega_G$ is a Gauduchon metric on
$\widetilde Y$ with $\eta\le C\widetilde\omega_G$. Then
\[
V_2(U)\le\int_{\Gamma'_{\rm reg}}\tilde\pi^*\omega_E^{k-2}\wedge
\tilde p^*\eta^2
\le C^2\int_{\Gamma'_{\rm reg}}\tilde\pi^*\omega_E^{k-2}\wedge
\tilde p^*\widetilde\omega_G^2 .
\]
The last integral is finite by Theorem~\ref{thm:Vm} with $m=n=2\le k-1$,
applied over each connected component of $\widetilde Y$. Theorem~\ref{t1.6} applies.
\end{proof}

\begin{remark}
The assumption $k\ge3$ in Corollaries~\ref{cor:cases}(a)
and~\ref{cor:singular} is necessary: the Hopf projection (Example~\ref{e8.1}) does
not extend when $k=2$. It also shows that the restriction $m\le k-1$ in
Theorem~\ref{thm:Vm} cannot be removed, since there $m=k=n=2$, $(H_2)$ holds
and $V_2=\infty$.
\end{remark}

\begin{remark}\label{rem:compare}
\cite[Corollary 3.1]{b11} concerns meromorphic correspondences with values in a disk-convex space $X$ of class $\mathcal G_1$. It gives extension near a concave boundary point outside an analytic set $A$ of pure codimension two, with $A=\emptyset$ if $X$ contains no branched spherical shell. A compact complex surface belongs to $\mathcal G_1$. That corollary is stated there as a reformulation, through symmetric powers, of the results on maps. The proof of Corollary~\ref{cor:singular} given here does not rely on it: it is based on the finiteness of $V_2$, and it also applies to singular surfaces.
\end{remark}

\section{Singular surface targets}
In this section $X$ is a reduced compact complex space of pure dimension $2$, possibly singular, with singular set $X_{\rm sing}$ (so $\dim X_{\rm sing}\le1$).
\begin{definition}[Hermitian metric on a reduced space]\label{d5.1}
A Hermitian metric on $X$ is a smooth positive $(1,1)$-form $\omega$ on $X_\reg$ such that every $x\in X$ has a neighbourhood $U$, a holomorphic embedding $j:U\hookrightarrow\Omega\subset\C^N$ onto a closed analytic subset, and a smooth Hermitian form $\tilde\omega$ on $\Omega$ with $\omega=j^*\tilde\omega$ on $U\cap X_\reg$.
\end{definition}
Fix a finite atlas $(U_\alpha,j_\alpha,\Omega_\alpha,\tilde\omega_\alpha)$ as above and open sets $U'_\alpha\Subset U_\alpha$ covering $X$. A meromorphic correspondence $F:\Ds\mto X$ of degree $d$ is defined as in Definition~\ref{d2.1}, with $X$ a complex space. Write the graph as $\Gamma=\Gamma_0\cup\Gamma_1$, where $\Gamma_0$ is the union of the irreducible components contained in $\Ds\times X_{\rm sing}$ and $\Gamma_1$ the union of the others. Then $\Gamma_1\cap p^{-1}(X_{\rm sing})$ is a nowhere dense analytic subset of $\Gamma_1$, hence $\mathcal H_{2k}$-null, and $p^*\omega$ is a smooth semipositive $(1,1)$-form on $\Gamma_{1,\reg}\cap p^{-1}(X_\reg)$. For $U\Subset\D^k$ put
\[V_m(U):=\int_{\Gamma_{1,\reg}\cap p^{-1}(X_\reg)\cap\pi^{-1}(U\setminus\{0\})}(\pi^*\oE)^{k-m}\wedge(p^*\omega)^m,\qquad0\le m\le k.\]
(The pull-back of $\omega$ to $\Gamma_0$ would depend on the choice of the local extensions $\tilde\omega_\alpha$, and we do not use it.) We say that a closed analytic set $A\subset\Ds\times X$ has finite volume over $U\Subset\D^k$ if for every $\alpha$ and every $U''\Subset U$ the Euclidean $2k$-dimensional volume of $({\rm id}\times j_\alpha)(A\cap(U''\times U'_\alpha))$ is finite. Over a compact subset of $\Ds$ this holds for every $A$, by Lelong's theorem.
\begin{proof}[Proof of Theorem~\ref{t1.6}]
\emph{Step 0: $V_m\equiv0$ for $m\ge3$.} On $\Gamma_{1,\reg}\cap p^{-1}(X_\reg)$ the form $p^*\omega$ is the pull-back of a $(1,1)$-form by a holomorphic map into the surface $X_\reg$, so it has rank $\le2$ and $(p^*\omega)^m=0$ for $m\ge3$.

\emph{Step 1: the part $\Gamma_0$ has finite volume.} Since $p(\Gamma_0)\subset X_{\rm sing}$ and $\dim X_{\rm sing}\le1$, let $\nu:C\to X_{\rm sing}$ be the normalization of the curve part of $X_{\rm sing}$ (a compact Riemann surface, possibly disconnected); components of $\Gamma_0$ lying over isolated points of $X_{\rm sing}$ are of the form $\Ds\times\{x\}$ and have finite volume. For each $\alpha$, $\nu^*(j_\alpha^*\tilde\omega_\alpha)$ is a smooth semipositive $(1,1)$-form on $C$ (locally $(j_\alpha\circ\nu)^*\tilde\omega_\alpha$), hence $\le C_1\omega_C$ for a Hermitian metric $\omega_C$ of $C$. The set $\Gamma'_0$ of those irreducible components of $({\rm id}\times\nu)^{-1}(\Gamma_0)$ which are $k$-dimensional is analytic and pure $k$-dimensional (${\rm id}\times\nu$ is finite), and each component maps onto $\Ds$ properly with generically finite fibres; so $\Gamma'_0$ is the graph of a meromorphic correspondence into the compact Riemann surface $C$. As $\ddc\omega_C=0$ (it is a $3$-form on a curve), Theorem~\ref{t1.3}(a) gives $V_1(\Gamma'_0)<\infty$, and $V_m(\Gamma'_0)=0$ for $m\ge2$ since $\dim C=1$. By Lemma~\ref{l2.3} the graph $\Gamma'_0$ has finite volume over every $U\Subset\D^k$. Since ${\rm id}\times\nu:\Gamma'_0\to\Gamma_0$ is onto and the pull-backs by $\nu$ of the chart metrics are dominated by $C_1\omega_C$ over $U'_\alpha$, $\Gamma_0$ has finite volume over $U$.

\emph{Step 2: $V_1(U)<\infty$ via resolution of singularities.} Let $\mu:\widetilde X\to X$ be a resolution of singularities \cite{b2}: $\widetilde X$ is a smooth compact complex surface (possibly disconnected), $\mu$ is proper and bimeromorphic, and $\mu:\widetilde X\setminus E\to X_\reg$ is biholomorphic, $E=\mu^{-1}(X_{\rm sing})$. The form $\mu^*\omega$ on $\widetilde X\setminus E$ coincides locally with $(j_\alpha\circ\mu)^*\tilde\omega_\alpha$, hence extends to a smooth semipositive $(1,1)$-form $\eta$ on $\widetilde X$. By Gauduchon's theorem \cite{b8}, $\widetilde X$ carries a metric $\tilde\omega_G$ with $\ddc\tilde\omega_G=0$, and by compactness $\eta\le C\tilde\omega_G$. The preimage $({\rm id}\times\mu)^{-1}(\Gamma_1)$ is analytic in $\Ds\times\widetilde X$; let $\Gamma'$ be the union of its irreducible components not contained in $\Ds\times E$. Each such component meets the open set $\Ds\times(\widetilde X\setminus E)$, where ${\rm id}\times\mu$ is a biholomorphism onto an open subset of $\Gamma_1$, so $\Gamma'$ is pure $k$-dimensional, and $\tilde\pi:\Gamma'\to\Ds$ is proper ($\widetilde X$ is compact). Let $\Sigma\subset\Ds$ be the union of $\pi(\Gamma_0)$, the branch locus of $\Gamma$, the image of $\Gamma'\cap(\Ds\times E)$, and the images of the singular and ramification loci of $\Gamma'$; by Remmert's theorem $\Sigma$ is a proper analytic subset, and over $\Ds\setminus\Sigma$ the map ${\rm id}\times\mu$ identifies $\Gamma'$ with a union of sheets of $\Gamma_1$. As in Steps 2--4 of the proof of Proposition~\ref{p2.7}, $\Gamma'$ is the graph of a meromorphic correspondence $\widetilde F:\Ds\mto\widetilde X$ (of degree $\le d$). Then, for $U\Subset\D^k$, with $\tilde p:\Gamma'\to\widetilde X$ the second projection, $p\circ({\rm id}\times\mu)=\mu\circ\tilde p$ and
\[V_1(U)=\int_{\Gamma'_\reg\setminus E}\tilde\pi^*\oE^{k-1}\wedge\tilde p^*\eta\le C\int_{\Gamma'_\reg}\tilde\pi^*\oE^{k-1}\wedge\tilde p^*\tilde\omega_G=C\,\widetilde V_1(U),\]
where $\widetilde V_1$ is the first mixed integral of $\widetilde F$ with respect to $\tilde\omega_G$ (the inequality uses the semipositivity of $\tilde\pi^*\oE^{k-1}$ and $\eta\le C\tilde\omega_G$). Applying Theorem~\ref{t1.3}(a) to each component of $\widetilde X$ gives $\widetilde V_1(U)<\infty$. Hence $V_1(U)<\infty$.

\emph{Step 3: necessity.} Suppose $F$ extends, with graph $\widehat\Gamma\subset\D^k\times X$ analytic. For $U\Subset\D^k$ and each $\alpha$ the set $\widehat\Gamma\cap(U\times U'_\alpha)$ is relatively compact, so by Lelong's theorem applied to the analytic set $({\rm id}\times j_\alpha)(\widehat\Gamma\cap(\D^k\times U_\alpha))\subset\D^k\times\Omega_\alpha$ its Euclidean volume is finite. On $\Gamma_{1,\reg}\cap p^{-1}(X_\reg)$ one has $(j_\alpha p)^*\tilde\omega_\alpha=p^*\omega$, so $V_2(U)$ is bounded by a finite sum of such volumes, hence $V_2(U)<\infty$.

\emph{Step 4: sufficiency.} Suppose $V_2(U)<\infty$ for a neighbourhood $U\Subset\D^k$ of $0$. By Steps 0 and 2, $V_m(U)<\infty$ for all $m\ge1$, and $V_0(U)<\infty$ as in Lemma~\ref{l2.3}. On the full-measure subset $\Gamma_{1,\reg}\cap p^{-1}(X_\reg)$ of $\Gamma_1$, for each $\alpha$ we have $(\pi^*\oE+(j_\alpha p)^*\tilde\omega_\alpha)^k=(\pi^*\oE+p^*\omega)^k=\sum_m\binom km(\pi^*\oE)^{k-m}\wedge(p^*\omega)^m$, so by Lemma~\ref{l2.3} and Step 0 the volume of $\Gamma_1$ over $U$ is $\sum_{m\le2}V_m(U)/(m!(k-m)!)<\infty$ (using Euclidean volume in the charts, which is dominated by the $\tilde\omega_\alpha$-volume on compact sets). With Step 1, $\Gamma$ has finite volume over $U$ in the sense above. For a point $(0,x)$ choose $\alpha$ with $x\in U'_\alpha$, and an open set $\Omega'_\alpha\subset\Omega_\alpha$ with $j_\alpha(U'_\alpha)=\Omega'_\alpha\cap j_\alpha(U_\alpha)$. The set $({\rm id}\times j_\alpha)(\Gamma\cap(\Ds\times U'_\alpha))$ is a pure $k$-dimensional analytic subset of $\Ds\times\Omega'_\alpha$ of locally finite $2k$-dimensional volume near $\{0\}\times\Omega'_\alpha$, so by Theorem~\ref{t2.6} its closure in $\D^k\times\Omega'_\alpha$ is analytic. Intersecting with $\D^k\times j_\alpha(U'_\alpha)$ and pulling back, $\overline\Gamma$ is a pure $k$-dimensional analytic subset of $\D^k\times X$, proper over $\D^k$ since $X$ is compact. The end of Step~1 and Steps 2--4 of the proof of Proposition~\ref{p2.7} do not use the smoothness of $X$, and show that $\overline\Gamma$ is the graph of a meromorphic correspondence of degree $d$ extending $F$.
\end{proof}
\begin{remark}\label{r5.2}
For a smooth surface $X$ one recovers Corollary~\ref{c1.4}. For $k\ge3$ the condition $V_2<\infty$ is automatically satisfied (Corollary~\ref{cor:singular}). The case of a singular target of dimension $n\ge3$ is not covered: a resolution of $X$ need not carry forms as in Definition~\ref{def:Hm}. The reduction to $V_2$ is specific to $\dim X=2$.
\end{remark}

\section{The period and the extension criterion}
Throughout this section $k=2$, $X$ is a compact complex manifold with a Hermitian metric $\omega$ satisfying $\ddc\omega=0$, $0<\varepsilon\le1$, and $f:B^2(\varepsilon)\setminus\{0\}\to X$ is holomorphic. Then $T=f^*\omega$ is a smooth positive $\ddc$-closed $(1,1)$-form on $B^2(\varepsilon)\setminus\{0\}$, and by Theorem~\ref{t1.2} its trace measure has finite mass on $B^2(\rho)\setminus\{0\}$ for $\rho<\varepsilon$. Let $\Te$ be the extension of $T$ by zero, a positive current of order zero on $B^2(\varepsilon)$ which does not charge $\{0\}$. Since $d(\dc\omega)=-\ddc\omega=0$, the form $\dc\omega$ is a closed $3$-form on $X$, and the number
\[c(f)=\int_{S_\rho}f^*(\dc\omega),\qquad S_\rho=\partial B^2(\rho)\ \text{with its boundary orientation},\]
is independent of $\rho\in(0,\varepsilon)$ by Stokes' theorem; it is the pairing of the class $[\dc\omega]\in H^3(X;\R)$ with the homology class of $f|_{S_\rho}$. Define a distribution $\mathsf D$ on $B^2(\varepsilon)$ by
\[\mathsf D(\varphi)=\langle\Te,\ddc\varphi\rangle=\int\Te\wedge\ddc\varphi,\qquad\varphi\in C^\infty_c(B^2(\varepsilon)).\]
\begin{proposition}\label{p6.1}
\textup{(i)} $\mathsf D$ is supported in $\{0\}$ and has order at most one. \textup{(ii)} If $\varphi\equiv1$ near $0$, then $\mathsf D(\varphi)=c(f)$. \textup{(iii)} If $f$ extends meromorphically across $0$, then $\mathsf D=0$; in particular $c(f)=0$.
\end{proposition}
\begin{proof}
(i) If $\supp\varphi\subset B^2(\varepsilon)\setminus\{0\}$ then $\mathsf D(\varphi)=\int\varphi\,\ddc T=0$, so $\supp\mathsf D\subset\{0\}$. Expanding $T\wedge\ddc\varphi$ as in the proof of Lemma~\ref{l3.1} (no closedness is used here),
\[\mathsf D(\varphi)=2\Bigl(\int\partial_1\db_1\varphi\,dt_{2\bar2}+\int\partial_2\db_2\varphi\,dt_{1\bar1}-\int\partial_2\db_1\varphi\,dt_{1\bar2}-\int\partial_1\db_2\varphi\,dt_{2\bar1}\Bigr),\]
so by \eqref{eq:cs}
\begin{equation}\label{eq:order}
|\mathsf D(\varphi)|\le C\|\partial^2\varphi\|_\infty\,\sigma_T(\supp\varphi\setminus\{0\}).
\end{equation}
Hence $\mathsf D$ has order $\le2$ and $\mathsf D=\sum_{|\alpha|\le2}c_\alpha\partial^\alpha\delta_0$ (multi-indices in the real coordinates). Fix $\varphi\in C^\infty_c(B^2(\varepsilon))$ with $\supp\varphi\subset B^2(R_0)$ and put $\varphi_\lambda(z)=\varphi(z/\lambda)$, $0<\lambda\le1$. Then $\mathsf D(\varphi_\lambda)=\sum_\alpha c_\alpha(-1)^{|\alpha|}\lambda^{-|\alpha|}\partial^\alpha\varphi(0)$, while by \eqref{eq:order}
\[|\mathsf D(\varphi_\lambda)|\le C\lambda^{-2}\|\partial^2\varphi\|_\infty\,\sigma_T(B^2(R_0\lambda)\setminus\{0\})=o(\lambda^{-2}),\]
because $\sigma_T$ is a finite measure on $B^2(R_0)\setminus\{0\}$ (shrink $R_0$ if necessary) and the sets $B^2(R_0\lambda)\setminus\{0\}$ decrease to the empty set as $\lambda\to0$. Multiplying by $\lambda^2$ and letting $\lambda\to0$ gives $\sum_{|\alpha|=2}c_\alpha\partial^\alpha\varphi(0)=0$ for all $\varphi$, so $c_\alpha=0$ for $|\alpha|=2$.

(ii) On a complex surface, for a real $(1,1)$-form $T$ with $\ddc T=0$ and a function $\varphi$, $T\wedge\ddc\varphi=d(T\wedge\dc\varphi-\varphi\,\dc T)$. Indeed $d(T\wedge\dc\varphi)=dT\wedge\dc\varphi+T\wedge\ddc\varphi$ and $d(\varphi\,\dc T)=d\varphi\wedge\dc T$, and, writing $d=\partial+\db$, $\dc=\frac i2(\db-\partial)$ and discarding the forms of bidegree $(3,1)$ and $(1,3)$, which vanish on a surface, one finds $dT\wedge\dc\varphi=\frac i2(\partial T\wedge\db\varphi-\db T\wedge\partial\varphi)=d\varphi\wedge\dc T$. Hence $d(T\wedge\dc\varphi-\varphi\,\dc T)=T\wedge\ddc\varphi$ (we used $\ddc T=0$ and that $T$ has even degree). Let $\varphi\equiv1$ on $B^2(\rho_0)$ with support in $B^2(\varepsilon)$, and $0<\rho<\rho_0$. As $\ddc\varphi=0$ on $B^2(\rho_0)$, Stokes' theorem on $B^2(\varepsilon)\setminus\overline{B^2(\rho)}$ gives
\[\mathsf D(\varphi)=\int_{S_\varepsilon}(T\wedge\dc\varphi-\varphi\,\dc T)-\int_{S_\rho}(T\wedge\dc\varphi-\varphi\,\dc T)=0+\int_{S_\rho}\dc T=\int_{S_\rho}f^*(\dc\omega)=c(f),\]
since $\varphi=0$ near $S_\varepsilon$, $\varphi=1$ and $\dc\varphi=0$ near $S_\rho$, and $\dc f^*\omega=f^*\dc\omega$.

(iii) Let $\hat f$ be a meromorphic extension with graph $\widehat\Gamma\subset B^2(\varepsilon)\times X$. The current $\widehat T=\hat\pi_*([\widehat\Gamma]\wedge p^*\omega)$ is $\ddc$-closed on $B^2(\varepsilon)$ by the proof of Lemma~\ref{l4.1}(b), it coincides with $T$ on $B^2(\varepsilon)\setminus\{0\}$, and it does not charge $\{0\}$, because $\hat\pi^{-1}(0)$ is a proper analytic subset of the irreducible $2$-dimensional $\widehat\Gamma$, hence of dimension $\le1$ and of $\mathcal H_4$-measure zero. So $\widehat T=\Te$, and $\mathsf D=0$. By (ii), $c(f)=0$.
\end{proof}
For holomorphic $f$ the first-order part also vanishes, and the period has a sign. Let $a_1(\zeta)=\int_{|z_2|<s}t_{2\bar2}(\zeta,z_2)\,dA(z_2)$ be the slice area, and $a_2$ the analogous quantity with the roles of $z_1,z_2$ exchanged; here $s>0$ is small and the notation is that of Proposition~\ref{p3.2}. Let $\tilde a_1(\zeta)=\int\chi(z_2)t_{2\bar2}(\zeta,z_2)\,dA(z_2)$ be the weighted slice area used in the proof of Proposition~\ref{p3.2} (with $\chi$ as there, $\chi\equiv1$ on $D(s)$ and $\supp\chi\subset D(s_1)$). Then $\tilde a_1-a_1=\int(\chi-1_{D(s)})t_{2\bar2}\,dA$ is an integral over the region $\{s\le|z_2|\le s_1\}$, a compact subset of the punctured ball for $|\zeta|\le r_1$, where $T$ is smooth; so $\tilde a_1-a_1$ is bounded. The same holds for $a_2$.
\begin{proposition}\label{p6.2}
In the situation of this section:
\begin{enumerate}[label=(\alph*)]
\item There is $c_0\ge0$ such that $a_j(z)=c_0\log\frac1{|z|}+O(1)$ as $z\to0$, $j=1,2$, and $c(f)=-\pi c_0\le0$. In particular $c(f)=0$ if and only if the slice areas $a_j$ are bounded near $0$.
\item $\sigma_T(B^2(\rho))=O(\rho^2\log\frac1\rho)$, and $\mathsf D(\varphi)=c(f)\varphi(0)$ for every $\varphi\in C^\infty_c(B^2(\varepsilon))$, i.e. $\ddc\Te=c(f)\delta_0$.
\end{enumerate}
\end{proposition}
\begin{proof}
(a) Let $a=\tilde a_1$ and let $g_l,\psi,H$ be as in the proof of Proposition~\ref{p3.2}, applied to $T$ on $B^2(\varepsilon)$ (take $r_1^2+s_1^2<\varepsilon^2$). Since $T$ is smooth on $B^2(\varepsilon)\setminus\{0\}$ and the integrands of the $g_l$ are supported in the compact set $\{|\zeta|\le r_1\}\times A\subset B^2(\varepsilon)\setminus\{0\}$, the $g_l$ have bounded densities on $D(r_1)$, so $\psi$ is bounded. Then $H=a-\psi$ is harmonic on $D(r_1)\setminus\{0\}$ and $H\ge-\sup|\psi|$. By B\^ocher's theorem \cite[Thm.~3.9]{b1}, $H=c_0\log\frac1{|\zeta|}+u_0$ with $c_0\ge0$ and $u_0$ harmonic on $D(r_1)$; thus $a=c_0\log\frac1{|\zeta|}+O(1)$, $a\in L^1(D(r_1))$ and, in $\mathcal D'(D(r_1))$, $\triangle a=h-2\pi c_0\delta_0$, $h=-4(g_0+\db g_1+\partial g_2)$. Take $u=v(\zeta)\chi(w)$ with $v\in C^\infty_c(D(r_1))$, $v\equiv1$ near $0$. The algebraic part of Lemma~\ref{l3.1} gives $\mathsf D(u)=2(\int\partial\db v\,da+\int v\,dg_0-\int\db v\,dg_1-\int\partial v\,dg_2)$ (all integrals converge: $\partial\db v$ vanishes near $\zeta=0$, and the $g_l$ are finite measures). By the equation for $\triangle a$,
\[\int\partial\db v\,da=\tfrac14\langle\triangle a,v\rangle=\tfrac14\langle h,v\rangle-\tfrac{\pi c_0}2v(0)=-\int v\,dg_0+\int\db v\,dg_1+\int\partial v\,dg_2-\tfrac{\pi c_0}2v(0),\]
hence $\mathsf D(u)=-\pi c_0v(0)=-\pi c_0$. Since $u\equiv1$ near $0$, Proposition~\ref{p6.1}(ii) gives $c(f)=-\pi c_0$. For $a_2$, exchange the roles of $z_1,z_2$: the same argument gives $a_2=c_0'\log\frac1{|z|}+O(1)$ with $-\pi c_0'=c(f)$, so $c_0'=c_0$. Finally the $O(1)$ is bounded, so $a_1$ is bounded near $0$ if and only if $c_0=0$.

(b) For $\rho\le s$ we have $B^2(\rho)\subset\{|\zeta|<\rho,|w|<s\}$ and hence $t_{2\bar2}(B^2(\rho))\le\int_{D(\rho)}a_1\,dA=O(\rho^2\log\frac1\rho)$; likewise for $t_{1\bar1}$ with $a_2$. Now let $\varphi\in C^\infty_c(B^2(\varepsilon))$; write $\varphi=\varphi(0)\eta+\varphi_1$ with $\eta\equiv1$ near $0$ and $\varphi_1(0)=0$, so $|\varphi_1(z)|\le C|z|$ and $|d\varphi_1|\le C$. Let $\chi_\rho(z)=\chi_0(|z|/\rho)$ with $\chi_0\in C^\infty(\R)$, $\chi_0=0$ near $0$ and $\chi_0=1$ on $[R_1,\infty)$. Since $\ddc T=0$ on $B^2(\varepsilon)\setminus\{0\}$ and $\chi_\rho\varphi_1$ has compact support there,
\[\mathsf D(\varphi_1)=\lim_{\rho\to0}\int T\wedge\chi_\rho\,\ddc\varphi_1=-\lim_{\rho\to0}\int T\wedge\bigl(\varphi_1\ddc\chi_\rho+d\chi_\rho\wedge\dc\varphi_1+d\varphi_1\wedge\dc\chi_\rho\bigr),\]
and $|\varphi_1\ddc\chi_\rho|\le C\rho^{-1}$, $|d\chi_\rho\wedge\dc\varphi_1|\le C\rho^{-1}$, $|d\varphi_1\wedge\dc\chi_\rho|\le C\rho^{-1}$, all supported in $\{\rho\le|z|\le R_1\rho\}$; so the modulus of the right side is at most $C\rho^{-1}\sigma_T(B^2(R_1\rho))=O(\rho\log\frac1\rho)\to0$. Hence $\mathsf D(\varphi_1)=0$, and $\mathsf D(\varphi)=\varphi(0)\mathsf D(\eta)=c(f)\varphi(0)$ by Proposition~\ref{p6.1}(ii).
\end{proof}
\begin{proof}[Proof of Theorem~\ref{t1.5}]
The formula $\ddc\Te=c(f)\delta_0$, the identity $c(f)=-\pi c_0\le0$ and the growth of the slice areas are Proposition~\ref{p6.2}. (i)$\Rightarrow$(ii) is Proposition~\ref{p6.1}(iii). (ii)$\Leftrightarrow$(iii): by Proposition~\ref{p6.2}(b), $\mathsf D=c(f)\delta_0$. (iii)$\Leftrightarrow$(iv) is Proposition~\ref{p6.2}(a). (i)$\Leftrightarrow$(v) is Theorem~\ref{t1.3}(b) with $k=2$. (ii)$\Rightarrow$(i) is Lemma 2.5(ii) of \cite{b11}. In \cite{b11} it is stated in the setting of \S2.2: $\omega$ is pluriclosed, $S$ is a compact complete pluripolar set of Hausdorff dimension zero, $f$ is holomorphic on $\D^2\setminus S$ with values in a disk-convex space (here a compact manifold), the trivial extension $\Te$ of $T=f^*\omega$ is a current because $T$ has locally summable coefficients, and $B\Subset\D^2$ is a ball with $\partial B\cap S=\emptyset$; if $\ddc\Te=0$ on $B$, then $f$ extends meromorphically onto $B$. These hypotheses hold here with $S=\{0\}$ (complete pluripolar, since $\{0\}=\{\log|z|=-\infty\}$), with $B=B^2(\rho)$, $\rho$ small (restrict $f$ to a bidisc inside $B^2(\varepsilon)$ and rescale it to $\D^2$), and with the local summability of the coefficients of $T$ given by Theorem~\ref{t1.2}.
\end{proof}
\begin{remark}\label{r6.3}
(a) As explained in the introduction, the equivalence of (i), (ii) and (iii) is essentially contained in \cite{b11}; (ii)$\Rightarrow$(i) is \cite[Lemma 2.5(ii)]{b11}, proved there using \cite{b10}.

(b) The number $c(f)$ depends on $\omega$ only through the class $[\dc\omega]\in H^3(X;\R)$, and on $f$ only through the homology class of $f(S_\rho)$. If $[\dc\omega]=0$ for some pluriclosed metric, then $c(f)=0$ for every $f$, so by Theorem~\ref{t1.5} every holomorphic map $B^2\setminus\{0\}\to X$ extends meromorphically. For the Hopf surface, $c(f)=-2\pi^2$ (Example~\ref{e8.1}), and $V_2$ diverges logarithmically. The identity $\mathsf D(\varphi)=c(f)$ of Proposition~\ref{p6.1}(ii) is the analogue of \cite[(3.5.3)]{b11}, and the sign $c(f)\le0$ agrees with \cite[Lemma 2.1(b)]{b11} and with the sign $\ddc\Te\le0$ given by \cite{b5}; Proposition~\ref{p6.2} gives the exact value.

(c) Proposition~\ref{p6.2} uses the smoothness of $T$ (the potential $\psi$ is bounded). For correspondences, or for maps with indeterminacy points accumulating at $0$ (the slice area may then be singular along the countable set $\pi(I_f)$, and extending the identity $\triangle a=h$ across it would require $\ddc f^*\omega=0$ as a current across $I_f$), only Proposition~\ref{p6.1}(i) is available, and Theorem~\ref{t1.5} is not claimed. It does not apply either when $k\ge3$.
\end{remark}
\begin{proposition}[A density criterion]\label{p6.4}
In the setting of this section let \[\nu_-=\liminf_{\rho\to0}\rho^{-2}\sigma_T(B^2(\rho)\setminus\{0\})\in[0,\infty].\] Then \textup{(i)} $|c(f)|\le C_0\nu_-$ for an absolute constant $C_0$, and \textup{(ii)} if $\nu_-=0$, then $\ddc\Te=0$.
\end{proposition}
\begin{proof}
For $\vartheta\in C^\infty_c(B^2(2))$ let $M_\vartheta=\max_{\alpha,\beta}\sup|\partial_\alpha\db_\beta\vartheta|$ and $\vartheta_\lambda=\vartheta(\cdot/\lambda)$, $0<\lambda<\varepsilon/2$. Then $\supp\vartheta_\lambda\subset B^2(2\lambda)$ and $M_{\vartheta_\lambda}=\lambda^{-2}M_\vartheta$. By the expansion in the proof of Proposition~\ref{p6.1}(i) and \eqref{eq:cs} (which gives $|t_{1\bar2}|\le\frac12\sigma_T$),
\begin{equation}\label{eq:dens}
|\mathsf D(\vartheta_\lambda)|\le4M_{\vartheta_\lambda}\sigma_T(B^2(2\lambda)\setminus\{0\})=4M_\vartheta\lambda^{-2}\sigma_T(B^2(2\lambda)\setminus\{0\}).
\end{equation}
(i) Fix once and for all $\vartheta\equiv1$ near $0$. By Proposition~\ref{p6.1}(ii), $\mathsf D(\vartheta_\lambda)=c(f)$ for all $\lambda$, hence $|c(f)|\le16M_\vartheta(2\lambda)^{-2}\sigma_T(B^2(2\lambda)\setminus\{0\})$; take the $\liminf$ as $\lambda\to0$.

(ii) By Proposition~\ref{p6.1}(i), $\mathsf D=c_0'\delta_0+\sum_{l=1}^4b_l\partial_{x_l}\delta_0$ (real coordinates $x_1,\dots,x_4$), so $\mathsf D(\vartheta_\lambda)=c_0'\vartheta(0)-\lambda^{-1}\sum_lb_l\partial_{x_l}\vartheta(0)$. Choose $\lambda_j\to0$ with $(2\lambda_j)^{-2}\sigma_T(B^2(2\lambda_j)\setminus\{0\})\to0$. By \eqref{eq:dens}, $\mathsf D(\vartheta_{\lambda_j})\to0$ for every fixed $\vartheta$. Taking $\vartheta$ with $\vartheta(0)=0$, $\partial_{x_l}\vartheta(0)=1$ and $\partial_{x_m}\vartheta(0)=0$ for $m\ne l$ gives $b_l=0$; then $\vartheta(0)=1$ gives $c_0'=0$.
\end{proof}
\begin{remark}\label{r6.5}
(a) Since $\sigma_T\le2\|df\|^2dV$ for $T=f^*\omega$, the condition $\nu_-=0$ holds as soon as $\int_{B^2(\rho)}\|df\|^2dV=o(\rho^2)$ along a sequence; in particular if $\|df\|=O(\|z\|^{-a})$ with $a<1$, or if $\|df\|$ is bounded.

(b) For $\omega$ pluriclosed, $\ddc\Te=0$ implies extension (Theorem~\ref{t1.5}), so $\nu_-=0$ is a sufficient condition for extension. It is not necessary: for $g=[z_1:z_2]$ one has $\sigma_T(B^2(\rho))=\pi^2\rho^2$ (Example~\ref{e8.2}), so $\nu_-=\pi^2>0$, although $g$ extends and $\mathsf D=0$. For the Hopf surface $\sigma_T(B^2(\rho))=2\pi^2\rho^2$, so $\nu_-=2\pi^2$, and $c(f)=-2\pi^2\ne0$.
\end{remark}

\section{Examples}
\begin{example}[Hopf surface]\label{e8.1}
Let $0<|\lambda|<1$, $H=(\C^2\setminus\{0\})/\langle z\mapsto\lambda z\rangle$, $q$ the quotient map and $f=q|_{\D^2_*}$. The form $\omega=\oE/\|z\|^2$ is invariant under $z\mapsto\lambda z$ and descends to a Hermitian metric on $H$. With $u=\log\|z\|^2$,
\[\omega=\tfrac12i\partial\db u+\tfrac12i\,\partial u\wedge\db u.\]
The first term is $\ddc$-closed; for the second, $\db(\partial u\wedge\db u)=\db\partial u\wedge\db u$ and $\partial(\db\partial u\wedge\db u)=-(\partial\db u)^2=0$, because $\partial\db u$ is the pull-back of the Fubini--Study form of $\PP^1$, of rank one. So $\ddc\omega=0$. Here $t_{\alpha\bar\beta}=\delta_{\alpha\beta}\|z\|^{-2}dV$, and for the ball $B_r\subset\D^2$, using $\oE^2=2\,dV$ and ${\rm vol}(S^3)=2\pi^2$,
\[V_1(B_r)=2\int_{B_r}\frac{dV}{\|z\|^2}=2\pi^2r^2<\infty,\qquad V_2(B_r\setminus B_\epsilon)=\int_{B_r\setminus B_\epsilon}\frac{2\,dV}{\|z\|^4}=4\pi^2\log\frac r\epsilon\to\infty\quad(\epsilon\to0).\]
By Theorem~\ref{t1.3}(b) $f$ does not extend. Note that the image of $f$ is the compact surface $H$, of finite volume as a set: the divergence of $V_2$ comes from the multiplicity. The slice areas are
\[a(z_1)=\int_{|z_2|<r}\frac{dA(z_2)}{|z_1|^2+|z_2|^2}=\pi\log\frac{|z_1|^2+r^2}{|z_1|^2}=2\pi\log\frac1{|z_1|}+O(1),\]
so the slice areas of the Hopf map grow logarithmically, as in the proof of Proposition~\ref{p3.2}; here $c_0=2\pi$.

Finally, the period of Proposition~\ref{p6.1} can be computed directly. For $T=\oE/\|z\|^2$ one has $t_{\alpha\bar\beta}=\delta_{\alpha\beta}\|z\|^{-2}dV$, so by the expansion used in the proof of Proposition~\ref{p6.1}(i), $\mathsf D(\varphi)=2\int\|z\|^{-2}(\partial_1\db_1+\partial_2\db_2)\varphi\,dV=\frac12\int\|z\|^{-2}\triangle_{\R^4}\varphi\,dV$. For a radial test function $\varphi=\Phi(\|z\|)$ with $\Phi\equiv1$ near $0$, polar coordinates give
\[\mathsf D(\varphi)=\tfrac12\cdot2\pi^2\int_0^\infty(r\Phi''+3\Phi')\,dr=\pi^2\bigl(\Phi(0)-3\Phi(0)\bigr)=-2\pi^2,\]
so $c(f)=-2\pi^2\ne0$ by Proposition~\ref{p6.1}(ii), in accordance with the non-extension of $f$ (Proposition~\ref{p6.1}(iii)), and with $c(f)=-\pi c_0=-2\pi^2$ (Proposition~\ref{p6.2}).
\end{example}
\begin{example}[Blow-up of the origin]\label{e8.2}
Let $g(z)=[z_1:z_2]:\D^2_*\to\PP^1$ with the Fubini--Study form $\omega_{FS}$, $\int_{\PP^1}\omega_{FS}=\pi$. The closure of its graph is $\{(z,[u:v]):z_1v=z_2u\}$, the blow-up of the origin; the fibre over $0$ is $\{0\}\times\PP^1$ and $g$ extends meromorphically but not holomorphically. Here $T=g^*\omega_{FS}=\frac i2\partial\db\log\|z\|^2$ and $t_{j\bar k}=(\delta_{jk}\|z\|^{-2}-\bar z_jz_k\|z\|^{-4})\,dV$, with eigenvalues $0$ and $\|z\|^{-2}$; hence $V_1(B_R)=\pi^2R^2$, $V_2(B_R)=0$, and the graph over $B_R$ has volume $\frac{\pi^2}2R^4+\pi^2R^2$. The slice areas are $a_r(z_1)=\int_{|z_2|<r}\frac{|z_1|^2dA(z_2)}{(|z_1|^2+|z_2|^2)^2}=\frac{\pi r^2}{|z_1|^2+r^2}$, which has the value $\pi$ at $z_1=0$, whereas the ordinary area of the constant map on $\{z_1=0,z_2\ne0\}$ is $0$: the exceptional fibre $\PP^1$ appears in the limit of the slices. The two examples show that a cluster set which is not a point does not by itself prevent extension:
\begin{center}
\begin{tabular}{lcc}
\toprule
& Hopf projection & $[z_1:z_2]$\\
\midrule
dimension of the cluster set & $2$ & $1$\\
$V_1$ near $0$ & finite & finite\\
$V_2$ near $0$ & infinite & zero\\
meromorphic extension & no & yes\\
\bottomrule
\end{tabular}
\end{center}
\end{example}
\begin{example}[A correspondence of degree two]\label{e8.3}
Let $X=\PP^1$ and $\Gamma=\{(z,[x:y])\in\D^2\times\PP^1:z_2x^2=z_1y^2\}$, an irreducible hypersurface. Over $z_1z_2\ne0$ the fibre has two points, $(x/y)^2=z_1/z_2$; it collapses to $[0:1]$ if $z_1=0\ne z_2$ and to $[1:0]$ if $z_2=0\ne z_1$. So $\Gamma\cap(\D^2_*\times\PP^1)$ is a correspondence of degree $2$, namely $\sqrt{\cdot}\circ[z_1:z_2]$, which is not a map; it has finite graph volume and extends by Theorem~\ref{t1.1}, and the fibre of the extended graph over $0$ is all of $\PP^1$.
\end{example}
\begin{remark}[Correspondences into pluriclosed targets]\label{r8.4}
Ivashkovich \cite[Example 3.5, \S3.3]{b11} constructs a compact elliptic surface $X$ and a two-valued meromorphic correspondence $Z=F^{-1}\circ q:\C^2_*\mto X$, where $q:\C^2_*\to H$ is the Hopf projection and $F:X\to H$ a finite holomorphic map (a branched covering), which does not extend to the origin, although all meromorphic maps into $X$ from a Hartogs figure extend. This is consistent with Theorem~\ref{t1.3}(b): for a Hermitian metric $\omega_X$ on $X$ one has $F^*\omega_H\le C\omega_X$, so on the graph of $Z$, where $F\circ p=q\circ\pi$, one gets $(p^*\omega_X)^2\ge C^{-2}\pi^*(q^*\omega_H)^2$, and $\int(q^*\omega_H)^2=\infty$ near $0$ by Example~\ref{e8.1}; hence $V_2=\infty$.
\end{remark}

\section{Remarks and open questions}
\begin{remark}[The case $\dim X<k$]\label{r9.1}
If $\dim X<k$, then $(f^*\omega)^k\equiv0$. For pluriclosed $X$ and $k\ge3$, meromorphic maps extend by Proposition~\ref{prop:known}; this covers all compact surfaces. For correspondences and non-pluriclosed targets, Theorem~\ref{thm:criterion}(b) reduces extension to the integrals $V_m$ for which $(H_m)$ is not available.
\end{remark}
\begin{question}\label{q9.2}
Let $X$ be a non-pluriclosed compact manifold of dimension $n\ge k\ge3$. Does $\int(f^*\omega)^k<\infty$ imply meromorphic extension of $f:\Ds\mto X$ across $0$? By Theorem~\ref{thm:criterion}(a) the answer is yes if $X$ satisfies $(H_m)$ for all $1\le m\le k-1$.
\end{question}
\begin{question}\label{q9.3}
Is there a lower bound $V_2(B_r\setminus B_\epsilon)\ge\kappa\,c(f)^2\log(r/\epsilon)$ for holomorphic $f$ as in Section 6, i.e. a quantitative form of Theorem~\ref{t1.5}? What is the analogue of Proposition~\ref{p6.2} and Theorem~\ref{t1.5} for correspondences, or for maps with indeterminacy accumulating at $0$?
\end{question}
\begin{question}\label{q9.4}
Let $V(r)=\Vol(\Gamma_f\cap(\{r<\|z\|<1\}\times X))$. Bounded $V$ implies extension (Theorem~\ref{t1.1}) and $V(r)\sim c\log(1/r)$ for the Hopf example. Does $V(r)=o(\log(1/r))$ imply extension?
\end{question}
\begin{question}\label{q9.5}
Let $\dim X=n\ge3$, $k\ge3$ and $1\le m\le\min(k-1,n-2)$. If $X$ does not satisfy $(H_m)$, is $V_m$ still finite when $n<k$, or when $V_k<\infty$ and $n\ge k$? The first equidimensional case is $k=n=3$: does $V_3<\infty$ imply $V_1<\infty$?
\end{question}
\subsection*{Acknowledgements}
The author thanks S. Ivashkovich for stimulating questions and for his comments on a previous version of this work.

\end{document}